\documentclass[11pt]{amsart}
\usepackage[T1]{fontenc}
\usepackage{lmodern,amsmath,amssymb,amsthm,mathtools}
\usepackage[margin=1in]{geometry}
\usepackage[colorlinks=true,linkcolor=blue,citecolor=blue,urlcolor=blue]{hyperref}
\usepackage{microtype}
\usepackage{graphicx}
\usepackage{combelow}
\usepackage{comment}
\usepackage{longtable,array,booktabs}
\numberwithin{equation}{section}
\newtheorem{proposition}{Proposition}[section]
\newtheorem{lemma}[proposition]{Lemma}
\newtheorem{theorem}[proposition]{Theorem}
\newtheorem{corollary}[proposition]{Corollary}
\newtheorem{definition}[proposition]{Definition}
\newtheorem{remark}[proposition]{Remark}
\newtheorem{example}[proposition]{Example}
\newcommand{\ket}[1]{\lvert #1\rangle}
\newcommand{\F}{\mathcal F}
\newcommand{\Q}{\mathbb Q}
\newcommand{\Z}{\mathbb Z}
\newcommand{\core}{\operatorname{core}}

\newcommand{\vac}{\ket{\varnothing}}
\DeclareMathOperator{\res}{res}
\newcommand{\Hilb}{\operatorname{Hilb}}

\title{$q$-Mullineux involution from quantum monodromy}
\author{Galyna Dobrovolska}
\address{Department of Mathematics, University of Haifa \\ 199 Abba Khoushy Avenue, Haifa 3103301, Israel}
\email{galdobr@gmail.com}
\author{Eugene Gorsky}
\address{Department of Mathematics, University of California Davis\\ One Shields Avenue, Davis CA 95616 USA}
\email{egorskiy@ucdavis.edu}
\author{Andrey Smirnov}
\address{Department of Mathematics\\
307A Phillips Hall\\ 
University of North Carolina at Chapel Hill\\
Chapel Hill
NC 27599 USA}
\email{asmirnov@unc.edu}
\begin{document}
\maketitle
\begin{abstract}

We study the operator $B$ describing the monodromy of the quantum connection for $\Hilb^{m}(\mathbb{C}^2)$ around the root-of-unity singularity located at $e^{2\pi i a/n} \in \mathbb{P}^1$. Using the level-one quantum Fock space and its commuting quantum affine and Heisenberg actions, we construct a natural square root $B=H^2$.
We construct a basis of the full Fock space that agrees with the Leclerc--Thibon canonical basis on $n$-regular partitions but differs from it in general, and show that the half-monodromy operator $H$ acts in this basis by a $q$-weighted extended Mullineux involution.
\end{abstract}

\section{Introduction}
\subsection{Wall crossing and quantum monodromy}
Wall-crossing operators $B_w(z)$ were introduced in \cite{OS} as building blocks for quantum difference equations for
Nakajima quiver varieties. For the Hilbert scheme $\Hilb^{m}(\mathbb{C}^2)$ of $m$ points in $\mathbb C^2$, these operators are associated with rational ``walls'' $w=a/n$, where $\gcd(a,n)=1$ and $n\leq m$. The formula in \cite[\S7.3.4]{OS} expresses $B_w(z)$ as a normally ordered exponential in the generators of the slope-$w$ Heisenberg subalgebra of the elliptic Hall algebra (EHA) acting on the equivariant $K$-theory of Hilbert schemes.

\begin{figure}[!htbp]
 \centering
 \includegraphics[width=0.48\textwidth]{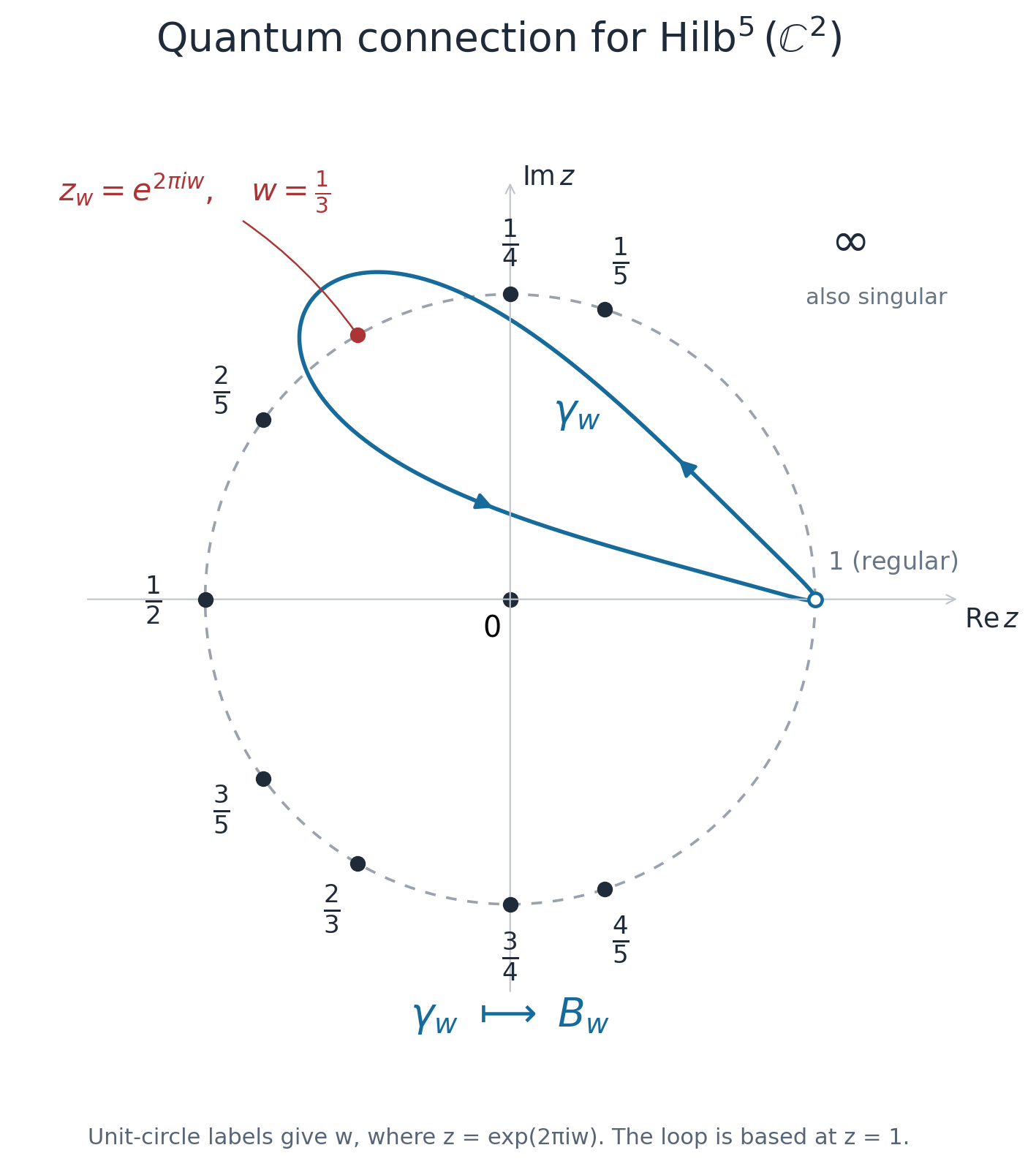}
 \caption{Singularities of the quantum connection for $\Hilb^{5}(\mathbb C^2)$. The labels on the unit circle are rational numbers $w$, representing singularities of the quantum connection at $e^{2\pi i w}$. The points $0$ and $\infty$ are also singular, while $1$ is regular. The positively oriented loop $\gamma_w$, based at $1$, encloses only $e^{2\pi i/3}$. The monodromy around this loop is $B_{1/3}(\infty)$.}
 \label{fig:monodromy-loop}
\end{figure}

In the limit $z\to\infty$, these operators also describe the monodromy of the quantum differential equation studied by Okounkov and Pandharipande \cite{OP}. More precisely, \cite[\S8, Theorem 17]{Smirnov} identifies the monodromy around the root-of-unity singularity labeled by $w$ with the matrix of $B_w(\infty)$, up to a common conjugation corresponding to the choice of base point; see Fig.~\ref{fig:monodromy-loop}. The rational number $w=a/n$ labels a singularity of the quantum connection, which in the multiplicative coordinate used in that paper is located at $e^{2\pi i w} \in \mathbb{P}^1$. We omit $w$ from the notations when it is clear from context, and refer to the limiting operators 
\begin{equation}
B:=B_w(\infty) \label{Bopermon}
\end{equation}
as quantum monodromy operators.

\subsection{Bases and quantum group actions}

The equivariant $K$-theory of the Hilbert scheme
$\Hilb^{m}(\mathbb{C}^2)$ is equipped with a family of natural
bases, called stable envelope bases; see \cite{MO,Oko} for the
definitions. This family is labeled by a slope
$s\in \mathbb{Q} \setminus \textrm{walls}$.
The stable basis depends on the slope $s$ in a piecewise
constant way: all slopes between adjacent walls give the
same stable envelope basis in $K$-theory.

It was proposed in \cite[Conjectures 1.2 and 1.4]{GN} and proved in \cite{KS} that,
after diagonal renormalization, the stable bases in
$K_T(\Hilb^{m}(\mathbb{C}^2))$ on the two sides of a wall
$w=a/n$ can be identified with the standard and costandard
bases of the level-one $U_q(\widehat{\mathfrak{gl}}_n)$
Fock representation. In particular, the change-of-basis
matrix between the stable bases on the two sides of the
wall coincides with the Leclerc--Thibon matrix $A(q)$
\cite{LT}, which describes the transition between the
standard and costandard bases of Fock space. As also noted
in \cite{GN}, this construction depends only on the
denominator $n$ of the fraction $a/n$, since the dependence
on $a$ can be absorbed into the normalization of the
stable basis.

In summary, for a rational number $w=a/n$, this
identification of bases gives an isomorphism
\begin{equation} \label{Fockhilb}
 \F \cong \bigoplus\limits_{m\geq 0} K_{T}\Big( \Hilb^{m}(\mathbb{C}^2)\Big)
\end{equation}
where $\F$ is the level-one
$U_q(\widehat{\mathfrak{gl}}_n)$ Fock representation.
Following the conventions of \cite[Theorems 5.2 and 5.3]{GN},
the standard and costandard bases in $\F$ are identified
with the normalized stable bases of slopes
$w+\varepsilon$ and $w-\varepsilon$, respectively,
in $K$-theory.

This picture also relates the quantum group actions on
the two sides of (\ref{Fockhilb}). The right-hand side
carries a natural action of the elliptic Hall algebra; see \cite{SV,FT} for the constructions.
For each slope $w=a/n$, the EHA contains a Heisenberg
subalgebra, called the slope-$w$ Heisenberg subalgebra;
see \cite[Section 7.1.6]{OS}.
On the other hand, the Fock module $\F$ carries an action
of the quantum Heisenberg algebra commuting with
$U_q(\widehat{\mathfrak{sl}}_n)$, as described in \cite{LT}.
Together, these give the level-one
$U_q(\widehat{\mathfrak{gl}}_n)$ Fock representation.

These Heisenberg actions agree under the identification
(\ref{Fockhilb}). More precisely, by \cite{NegutStable},
as formulated in \cite[Theorem 5.2]{GN}, the action of the
slope-$w$ Heisenberg subalgebra of EHA on the $K$-theory of Hilbert schemes, written in
the suitably renormalized stable basis of slope
$w+\varepsilon$, coincides with the Heisenberg action of
\cite{LT} in the standard basis of level-one Fock space.

Using the identification (\ref{Fockhilb}) and the
expression for (\ref{Bopermon}) in terms of the slope-$w$
Heisenberg algebra, we can model the monodromy of the
quantum connection along the loop $\gamma_w$, with
$w=a/n$, shown in Fig.~\ref{fig:monodromy-loop},
using the Fock representation $\F$ and its commuting
quantum affine and Heisenberg actions.

\subsection{Monodromy operator $B$ and its Gauss decomposition}
Fix $n\geq2$. Let $\F$ be the Leclerc--Thibon Fock space with standard basis $\ket\lambda$, indexed by partitions $\lambda$. Its commuting  quantum affine and Heisenberg actions are recalled in Section~\ref{sec:fock}. We normalize the bosons by
\[
 [b_r,b_{-s}]=\delta_{rs}\kappa_r,
 \qquad \kappa_r=r\frac{1-q^{-2nr}}{1-q^{-2r}},\qquad r,s>0.
\]

Let $\tau$ be the Leclerc-Thibon bar involution on $\F$ \cite{LT},
which is semilinear with respect to $q\mapsto q^{-1}$.
The vectors $ \overline{\ket\lambda}=\tau\ket{\lambda}$ form the costandard basis of $\F$.
We define the matrix $A(q)$ by
\[
\overline{\ket\lambda}
=
\sum_{\mu} A_{\mu\lambda}(q)\ket{\mu}.
\]
Thus, the columns of $A(q)$ are the coordinates of the
costandard basis vectors in the standard basis.

The monodromy operator (\ref{Bopermon}) is expressed  via the bosons as:
\begin{equation} 
 B=:\!\exp\left(-\sum_{r\geq1}\frac{1-q^{-2r}}r\,b_{-r}b_r\right)\!: .
 \label{eq:intro-B}
\end{equation}
Normal ordering places all annihilation operators on the right. 

Our project started from the following observation. 

\begin{theorem}
\label{thm: LU decomposition intro}
The matrix of the monodromy operator (\ref{eq:intro-B}) in the standard basis with decreasing dominance order has the following Gauss decomposition:
\begin{equation}
 B=L(q)\,\mathsf D(q)\,U(q),\qquad
 L(q)=A(q),\quad \mathsf D(q)=q^{-2\Omega},\quad
 U(q)=A(q)^t=T A(q)T.
 \label{eq:intro-gauss}
\end{equation}
Here $T\ket\lambda=\ket{\lambda^t}$ is transposition of partitions, and
\[
\Omega\ket\lambda=\omega_n(\lambda)\ket\lambda,
 \qquad \omega_n(\lambda)=\frac{|\lambda|-|\core_n(\lambda)|}{n}.
\]
\end{theorem}


The formula \eqref{eq:intro-gauss} is surprising because \eqref{eq:intro-B} involves only the Heisenberg action, whereas its lower Gauss factor recovers the entire bar involution matrix. Thus, quantum monodromy determines the bar involution and, through it, the canonical bases. 

\subsection{Half-monodromy and the Mullineux action}
Observe that the transposition preserves the size of a partition and sends its
$n$-core to the transpose of that core, so it leaves
$\omega_n(\lambda)$ unchanged. Moreover, the bar involution
mixes only partitions of the same size and with the same
$n$-core, so $A(q)$ preserves the eigenspaces of $\Omega$. This means that the operators $A(q)$ and $T$ commute with $q^{-\Omega}$ and from \eqref{eq:intro-gauss}  we obtain
$$
B= H^2
$$
where
\begin{equation}
 H=q^{-\Omega}A(q)T.
 \label{eq:intro-H}
\end{equation}
It is therefore natural to call $H$ a {\it half-monodromy} operator. It has the following intrinsic definition
\[
 H=q^{-\Omega}\tau J,\qquad
 J\bigl(a(q)\ket\lambda\bigr)=a(q^{-1})\ket{\lambda^t},
\]
so that (\ref{eq:intro-H}) is the matrix of this operator in the standard basis. 
Both $\tau$ and $J$ are semilinear, so $H$ is linear. The entries of the matrices $B$ and $A(q)$ are Laurent polynomials in $q$. However, we have the following observation: 

\begin{theorem}
The matrix elements of the half-monodromy matrix (\ref{eq:intro-H})  are polynomials in $q^{-1}$:
\begin{equation} \label{polyprop}
 H_{\lambda\mu}(q)\in\Z[q^{-1}].
\end{equation}
\end{theorem}

We find that the half-monodromy also has a simple representation-theoretic meaning.
In \cite{LT} Leclerc and Thibon defined the canonical basis $G(\mu)$ in the Fock space. They also proved that the vectors $G(\mu)$ for $n$-regular partitions $\mu$ span the basic representation of $\widehat{\mathfrak{sl}}_n$ generated by the vacuum $\vac$ under the action of $f_i$. 

We prove that for $n$-regular $\mu$ the half-monodromy acts on $G(\mu)$ as follows:
\[
HG(\mu)=G(m_n(\mu))\qquad(\mu\text{ $n$-regular}),
\]
where $m_n$ is the Mullineux involution \cite{KleshchevIII,Mullineux}. The key observation is that $H$ intertwines the operators $f_i$ with opposite residue labels:
\[
 Hf_i=f_{-i}H,\qquad H\vac=\vac.
\]
By the work of Kleshchev \cite{KleshchevIII}, this exactly matches the Mullineux involution on the corresponding crystal.


More generally, every partition $\lambda$ has a unique decomposition  $\lambda=\mu\sqcup\nu^{\sqcup n}$, where $\mu$ is $n$-regular and $\nu^{\sqcup n}$ repeats every part of $\nu$ $n$ times. We define 
\begin{equation} \label{vlambda}
v_\lambda=s_\nu[b_-]G(\mu),\qquad p_r[b_-]=b_{-r},
\end{equation}
where $s_\nu[b_-]$ is the Schur polynomial in the boson creation operators $b_{-r}$. The vectors $v_{\lambda}$  coincide with $G(\lambda)$ for $n$-regular $\lambda$, but in general they form a different basis of $\F$. The extended Mullineux involution is defined by
\[
 m_n^{\mathrm{ext}}(\lambda)=m_n(\mu)\sqcup(\nu^t)^{\sqcup n}.
\]
We can state our main result using these notations.
\begin{theorem}
We have 
\begin{equation}
 {Hv_\lambda=(-1)^{(n-1)|\nu|}q^{-n|\nu|}
 v_{m_n^{\mathrm{ext}}(\lambda)}.}
\end{equation}
Thus $H$ is a $q$-weighted lift of the extended Mullineux involution $m_n^{\mathrm{ext}}$.
\end{theorem}

\begin{corollary}
The monodromy operator $B=H^2$ is diagonal in the basis $v_{\lambda}$ with eigenvalues $q^{-2n|\nu|}$.
\end{corollary}


The connection between Mullineux involutions and wall crossing has categorical precedents. Losev \cite{Losev2,Losev3,Losev}  and Shan-Vasserot \cite{Shan,ShanV} studied wall-crossing bijections and the Heisenberg crystal in cyclotomic Cherednik categories $\mathcal O$. Gerber, Jacon, and Norton \cite{GJN} constructed a generalized Mullineux involution from commuting crystal structures and relate it to wall-crossing and Ringel duality. In level one their construction includes the transformation $(\mu,\nu)\mapsto(m_n(\mu),\nu^t)$ used here. 

Our work is closely related to the project of Bezrukavnikov and Okounkov \cite{BO} on the categorical realization of quantum monodromy. The setting, however, is somewhat different: in \cite{BO}, monodromy is described through its action on the indecomposable summands of tilting bundles associated with the chambers between rational walls $w=a/n$. The classes of these summands define a basis in equivariant $K$-theory that differs from the basis $v_\lambda$ considered in this paper.

\section*{Acknowledgments}

The authors are grateful to Roman Bezrukavnikov and Andrei Okounkov for many useful conversations on this subject over the years. 

The paper is partially based upon work supported by the National Science Foundation under Grant DMS-2424139, while the authors were in  residence at the Simons Laufer Mathematical Sciences Institute in Berkeley, California, during the Fall 2026 semester. 

The work of E. G. was partially supported by the NSF grant DMS-2302305. 
The work of A. S. is partially
supported by NSF grant DMS-2401380 by the Simons Foundation grant “Travel Support
for Mathematicians” and by a grant of access to OpenAI models through the ChatGPT for Academic Researchers program.

The authors used AI models to assist with language editing, exploratory computations, and discussions of mathematical arguments. The authors take full responsibility for the results and proofs presented in this paper.

\section{Fock space}\label{sec:fock}
\subsection{Partitions, residues, and the standard basis}
\label{sec: partitions}
Fix an integer $n\geq2$ and an indeterminate $q$. Let $\mathcal P$ be the set of partitions and put
\begin{equation}
 \F=\bigoplus_{\lambda\in\mathcal P}\Q(q)\ket\lambda,
 \qquad \F[d]=\bigoplus_{|\lambda|=d}\Q(q)\ket\lambda.
\end{equation}
The vectors $\ket\lambda$ form the \emph{standard basis} of $\F$, and $\vac$ is the vacuum vector. We draw Young diagrams in the English convention: row lengths decrease from top to bottom. A box $\gamma=(a,b)$ has content $c(\gamma)=b-a$ and residue $\res(\gamma)=b-a\pmod n$. Write
\begin{equation}
 N_i(\lambda)=\#\{(a,b)\in\lambda:b-a\equiv i\pmod n\},
 \qquad i\in\Z/n\Z.
\end{equation}
Thus $|\lambda|=\sum_iN_i(\lambda)$. 

A box $\gamma$ is \emph{addable} for $\lambda$ if $\gamma\notin \lambda$ and $\lambda\cup \gamma$ is a partition; 
a \emph{removable} box is defined similarly. We denote the sets of addable and removable boxes with  residue $i$  by $\mathsf A_i(\lambda)$ and $\mathsf R_i(\lambda)$, and set
\begin{equation}
 \eta_i(\lambda)=|\mathsf A_i(\lambda)|-|\mathsf R_i(\lambda)|.
\end{equation}
Note that
\begin{equation}
\eta_i(\lambda)=\delta_{i0}-2N_i(\lambda)+N_{i-1}(\lambda)+N_{i+1}(\lambda).
 \label{eq:hN}
\end{equation}
When $n=2$ the two neighboring terms coincide and are counted twice.

If 
$\gamma$ is an addable box for $\lambda$ with $\res(\gamma)=i$, define
\begin{align}
 \eta_i^R(\lambda,\gamma)&=
 \#\{\alpha\in\mathsf A_i(\lambda):c(\alpha)>c(\gamma)\}
 -\#\{\alpha\in\mathsf R_i(\lambda):c(\alpha)>c(\gamma)\},\\
 \eta_i^L(\lambda,\gamma)&=
 \#\{\alpha\in\mathsf A_i(\lambda):c(\alpha)<c(\gamma)\}
 -\#\{\alpha\in\mathsf R_i(\lambda):c(\alpha)<c(\gamma)\}.
\end{align}
The distinguished box $\gamma$ is excluded.

\subsection{The quantum affine action}
We use the level-one action of $U_q(\widehat{\mathfrak{sl}}_n)$ on $\F$ in the conventions of Leclerc--Thibon, with the sign normalizations specified below; see \cite[\S2]{LT} and \cite[\S1.1]{Lam}. In the standard basis,
\begin{align}
 f_i\ket\lambda
 &=\sum_{\gamma\in\mathsf A_i(\lambda)}
 q^{\eta_i^R(\lambda,\gamma)}\ket{\lambda\cup\gamma},\label{eq:f}\\
 e_i\ket\mu
 &=\sum_{\substack{\gamma\in\mathsf R_i(\mu)\\\lambda=\mu\setminus\gamma}}
 q^{-\eta_i^L(\lambda,\gamma)}\ket\lambda,\label{eq:e}\\
 q^{h_i}\ket\lambda&=q^{\eta_i(\lambda)}\ket\lambda.
 \label{eq:cartan}
\end{align}
We also write $h_i\ket\lambda=\eta_i(\lambda)\ket\lambda$.
In \eqref{eq:e}, the boundary statistics are computed in the \emph{smaller} partition $\lambda$. The same strict left count can be computed in $\mu$: adding $\gamma$ changes no other boundary node of residue $i$.

Let $(a_{ij})$ be the affine Cartan matrix of type $A_{n-1}^{(1)}$. For $n=2$ the two off-diagonal entries are $-2$. The operators $e_i,f_i,q^{h_i}$ define a level one representation of the quantum affine Lie algebra $U_q(\widehat{\mathfrak{sl}_n})$ and satisfy the relations:
\begin{align}
 [e_i,f_j]&=\delta_{ij}\frac{q^{h_i}-q^{-h_i}}{q-q^{-1}},\\
 q^{h_i}f_jq^{-h_i}&=q^{-a_{ij}}f_j, \qquad
 q^{h_i}e_jq^{-h_i}=q^{a_{ij}}e_j,
\end{align}
\begin{equation}
\label{eq: quantum serre}
 \sum_{r=0}^{1-a_{ij}}(-1)^r
 \begin{bmatrix}1-a_{ij}\\r\end{bmatrix}_q
 f_i^{1-a_{ij}-r}f_jf_i^r=0,\quad i\neq j
\end{equation}
together with the analogue of \eqref{eq: quantum serre} for  $e_i$. Here $[r]_q=(q^r-q^{-r})/(q-q^{-1})$ and the brackets denote $q$-binomial coefficients. All Cartan operators $h_i$ commute. The level-one condition corresponds to the fact that  $\sum_i h_i=1$ on $\F$.



\subsection{Heisenberg operators and ribbons}
Write $b_{-r}$ for the creation and $b_r$ for the annihilation operators, $r>0$. The Kashiwara--Miwa--Stern Heisenberg action on $\F$ \cite{KMS} is normalized by
\begin{equation}
 [b_r,b_{-s}]=\delta_{rs}\kappa_r,
 \qquad \kappa_r=r\frac{1-q^{-2nr}}{1-q^{-2r}},\qquad r,s>0,
 \label{eq:heis}
\end{equation}
with $[b_r,b_s]=[b_{-r},b_{-s}]=0$. 
Moreover,
\begin{equation}
 [b_r,e_i]=[b_r,f_i]=[b_r,h_i]=0.
\end{equation}

Given a symmetric function $f$, we define the corresponding elements of the Heisenberg algebra $f[b_{\pm}]=f[p_r\mapsto b_{\pm r}]$ by substituting $b_{\pm r}$ for power sums $p_r$: $p_r[b_{\pm}]=b_{\pm r}$. 

An $n$-ribbon $R$ is an edge-connected skew diagram of $n$ boxes which does not contain a $2\times2$ square. Its height $h(R)$ is the number of occupied rows minus one. A horizontal $n$-ribbon strip of weight $k$ is a skew shape $\mu\setminus \lambda$ tiled by $k$ such ribbons, each of whose northeast boxes lies on the northern boundary of the entire skew shape. 
The admissible tiling is unique. Its total height is
\begin{equation}
 h(\mu/\lambda)=\sum_{R\text{ in the tiling}}h(R).
\end{equation}
Note that $|\mu|-|\lambda|=nk$.
Define $V_0=U_0=1$ and
\begin{align}
 V_k\ket\lambda
 &=\sum_{\substack{\mu/\lambda\text{ horizontal }n\text{-ribbon strip}\\
 |\mu|-|\lambda|=nk}}
 (-q)^{-h(\mu/\lambda)}\ket\mu,\label{eq:V}\\
 U_k\ket\mu
 &=\sum_{\substack{\mu/\lambda\text{ horizontal }n\text{-ribbon strip}\\
 |\mu|-|\lambda|=nk}}
 (-q)^{-h(\mu/\lambda)}\ket\lambda.\label{eq:U}
\end{align}
These operators satisfy $V_k=h_k[b_-]$ and $U_k=h_k[b_+]$, so that
\begin{align}
 \sum_{k\geq0}V_kz^k&=\exp\left(\sum_{r\geq1}\frac{b_{-r}}r z^r\right),\label{eq:genV}\\
 \sum_{k\geq0}U_kz^k&=\exp\left(\sum_{r\geq1}\frac{b_r}r z^r\right).\label{eq:genU}
\end{align}
More generally, we will need the Schur operators $s_\nu[b_-]$ in the Heisenberg algebra. These can be written as follows:
\begin{equation}
\label{eq: def schur heisenberg}
 s_\nu[b_-]=\det\bigl(V_{\nu_i-i+j}\bigr)_{1\leq i,j\leq\ell(\nu)}
 =\sum_{\rho\vdash|\nu|}\frac{\chi^\nu(\rho)}{z_\rho}
 b_{-\rho_1}\cdots b_{-\rho_{\ell(\rho)}},
\end{equation}
where $V_j=0$ for $j<0$ and $z_\rho=\prod_r r^{m_r(\rho)}m_r(\rho)!$.


\begin{remark}
With our definitions of $\eta^L$ and ribbon height, the minus sign in the exponent of \eqref{eq:e} and the factor $(-1)^{h}$ in \eqref{eq:V} are essential. They correct the unsigned displays in equations (3), (8), and (9) of the early arXiv version \cite{LT}; the signed ribbon convention is explicit in \cite{Lam}. For example, when $n=3$,
\[
 b_{-1}\vac=\ket3-q^{-1}\ket{2,1}+q^{-2}\ket{1,1,1}.
\]
Our degree convention is $D=-N_0$, as in \cite{LT}; Lam uses the opposite degree convention and the opposite sign for residues. These choices must not be mixed.
\end{remark}

\subsection{The   operator $\Omega$}
Let $\core_n(\lambda)$ be the partition obtained by successively removing rim $n$-ribbons until none remains. The resulting core is independent of the removal sequence. Define
\begin{equation}
 \omega_n(\lambda)=\frac{|\lambda|-|\core_n(\lambda)|}{n},
 \qquad \Omega\ket\lambda=\omega_n(\lambda)\ket\lambda,
 \qquad q^\Omega\ket\lambda=q^{\omega_n(\lambda)}\ket\lambda.
 \label{eq:omega-core}
\end{equation}
Note that $\omega_n(\lambda)$ is a nonnegative integer: it counts the number of ribbons removed on reaching the core. It is also the total size of the $n$-quotient \cite[\S2]{GKS} (see also \cite{Nagao} for more details on cores and quotients).  

\begin{proposition}
The operator in \eqref{eq:omega-core} has eigenvalues
\begin{align}
 \omega_n(\lambda)
 &=N_0(\lambda)-\frac12\sum_{i=0}^{n-1}(N_i(\lambda)-N_{i+1}(\lambda))^2\label{eq:omega-N}\\
 &=N_0(\lambda)+\sum_{i=0}^{n-1}N_i(\lambda)N_{i+1}(\lambda)
 -\sum_{i=0}^{n-1}N_i(\lambda)^2.
\end{align}
Here $N_n=N_0$; for $n=2$ the mixed sum is $2N_0N_1$.
\end{proposition}
\begin{proof}
Put $c_i=N_i-N_{i+1}$. A rim $n$-ribbon contains one box of each residue, so all $c_i$ are unchanged on passing to the core. In the standard abacus convention these are the balanced runner charges. The core-size formula \cite[Bijection 2]{GKS} reads
\[
 |\core_n(\lambda)|=\frac n2\sum_i c_i^2+\sum_{i=0}^{n-1}i c_i.
\]
Since $\sum_i i(N_i-N_{i+1})=|\lambda|-nN_0$, substitution gives \eqref{eq:omega-N}. Expanding the squares gives the second expression.
\end{proof}

\begin{lemma}
\label{lem:Omega commutation}
We have:
\begin{equation}
 [\Omega,b_r]=-r b_r,\qquad q^\Omega b_rq^{-\Omega}=q^{-r}b_r.
  \label{eq:omega-b}
\end{equation}
and
\begin{equation}
 q^\Omega f_iq^{-\Omega}=f_iq^{h_i-1}.
 \label{eq:omega-f}
\end{equation}
\end{lemma}

\begin{proof}
Adding an $r$-tuple of ribbons to a partition $\lambda$ increases $\omega_n(\lambda)$ by $r$, so $[\Omega,V_r]=rV_r$ and $[\Omega,U_r]=-rU_r$ for $r>0$. Therefore $[\Omega,b_r]=-rb_r$ for all $r$.

Furthermore, adding an $i$-box to $\lambda$ changes $N_i(\lambda)$ by $1$ and does not change $N_j(\lambda)$ for $j\neq i$. Therefore $\omega_n(\lambda)$ changes by 
$$
\delta_{i,0}+N_{i+1}(\lambda)+N_{i-1}(\lambda)-2N_i(\lambda)-1=\eta_i(\lambda)-1.
$$ 
This implies $[\Omega,f_i]=f_i(h_i-1)$ and equation \eqref{eq:omega-f}.
\end{proof}


\section{The bar involution and bases}\label{sec:bases}
\subsection{The bar involution and the costandard basis}
Let $\overline{a(q)}=a(q^{-1})$ on $\Q(q)$.  By \cite[Theorem 3.2]{LT} there exists a unique semilinear map (called the bar involution) $\tau:\F\to\F$ satisfying
\begin{equation}
 \tau(a(q)v)=a(q^{-1})\tau(v),\qquad
 \tau\vac=\vac,\qquad
 \tau f_i=f_i\tau,\qquad \tau b_{-r}=b_{-r}\tau\quad(r>0).
 \label{eq:tau}
\end{equation}
The \emph{costandard basis} of $\F$ is defined by 
\begin{equation}
 \overline{\ket\lambda}=\tau\ket\lambda
\end{equation}
The matrix $A(q)$ is defined as a transition matrix between the standard and the costandard bases:
\begin{equation}
 \overline{\ket\lambda}=\sum_\mu A_{\mu,\lambda}(q)\ket\mu.
\end{equation}
\begin{theorem}(\cite[Theorem 3.3]{LT})
\label{thm: LT matrix A}
The matrix $A=(A_{\mu,\lambda})$ has the following properties.
\begin{itemize}
\item[(a)] $A_{\mu,\lambda}(q)\in \Z[q,q^{-1}]$.
\item[(b)] $A_{\mu,\lambda}=0$ unless $|\mu|=|\lambda|$, $\mu\le \lambda$ in dominance order and $\lambda,\mu$ have the same $n$-core.
\item[(c)] $A_{\mu,\mu}(q)=1$.
\item[(d)] $A_{\mu,\lambda}(q)=A_{\lambda^t,\mu^t}(q)$.
\end{itemize}
\end{theorem}


We have 
\begin{equation}
 A(q)A(q^{-1})=I,\qquad T A(q)T=A(q)^t,\quad \Omega A(q)=A(q)\Omega.
 \label{eq:A-properties}
\end{equation}
where $T\ket\lambda=\ket{\lambda^t}$. The first equation in \eqref{eq:A-properties} follows from $\tau^2=1$, the second from Theorem \ref{thm: LT matrix A}(d) and the third from Theorem \ref{thm: LT matrix A}(b).



\subsection{The two canonical bases}
Set $\mathcal L_+=\bigoplus_\lambda\Z[q]\ket\lambda$ and
$\mathcal L_-=\bigoplus_\lambda\Z[q^{-1}]\ket\lambda$.
The canonical bases $G(\lambda)$ and $G^-(\lambda)$ are characterized by
\begin{align}
 \tau G(\lambda)&=G(\lambda),&G(\lambda)-\ket\lambda&\in q\mathcal L_+,\\
 \tau G^-(\lambda)&=G^-(\lambda),&G^-(\lambda)-\ket\lambda&\in q^{-1}\mathcal L_-.
 \label{eq:canonical}
\end{align}
Existence and uniqueness follow from \cite[Theorem 4.1]{LT}. 
The transition matrices between these bases and the standard basis $\ket{\lambda}$ are given by the affine Kazhdan--Lusztig polynomials, and their relation to decomposition matrices of quantized Schur algebras is established in \cite{VV}; see also \cite{Losev2,Losev3,Losev,Shan,ShanV} for more context and connections with representation theory of Cherednik algebras. 

\begin{example}[$n=2$, degree $2$]
In the order $(2),(1,1)$,we have
\[
 A(q)=\begin{pmatrix}1&0\\q-q^{-1}&1\end{pmatrix}.
\]
The canonical vectors are
\begin{align*}
 G(2)&=\ket2+q\ket{1,1},&G(1,1)&=\ket{1,1},\\
 G^-(2)&=\ket2-q^{-1}\ket{1,1},&G^-(1,1)&=\ket{1,1}.
\end{align*}
For example, $\tau G(2)=\ket2+(q-q^{-1})\ket{1,1}+q^{-1}\ket{1,1}=G(2)$.
\end{example}

\begin{example}[$n=3$, degree $3$]
In the order $(3),(2,1),(1,1,1)$, one obtains
\[
 A(q)=\begin{pmatrix}
 1&0&0\\ q-q^{-1}&1&0\\ q^{-2}-1&q-q^{-1}&1
 \end{pmatrix}.
\]
Consequently,
\begin{align*}
 G(3)&=\ket3+q\ket{2,1},\\
 G(2,1)&=\ket{2,1}+q\ket{1,1,1},\\
 G(1,1,1)&=\ket{1,1,1},
\end{align*}
whereas
\begin{align*}
 G^-(3)&=\ket3-q^{-1}\ket{2,1}+q^{-2}\ket{1,1,1},\\
 G^-(2,1)&=\ket{2,1}-q^{-1}\ket{1,1,1},\\
 G^-(1,1,1)&=\ket{1,1,1}.
\end{align*}
All identities follow by applying $A(q)$ to the coefficient columns with $q$ inverted and checking \eqref{eq:canonical}.
\end{example}

\subsection{Another global basis}
A partition is $n$-regular if every part occurs fewer than $n$ times. Let
$V=M(\Lambda_0)=U_q^-\vac\subset\F$. The space $V$ is generated by $\vac$ under the action of $f_i$.
We refer to \cite{LT,LT2} for more details.

\begin{theorem}(\cite{LT},\cite[Remark 7.12]{LT2})
\label{thm: LT canonical basis}
The vectors $G(\mu)$ for $n$-regular $\mu$ form a canonical basis of $V$.
\end{theorem}

The decomposition theorem \cite{KMS}, also recalled in \cite[Theorem 4]{Lam}, gives
\begin{equation}
 V\otimes\Q(q)[p_1,p_2,\ldots]\xrightarrow{\sim}\F,
 \qquad u\otimes P\longmapsto P[b_-]u.
 \label{eq:tensor}
\end{equation}
Every partition admits a unique   decomposition
\begin{equation}
 \lambda=\mu\sqcup\nu^{\sqcup n},\ \mu\text{ $n$-regular}.
 \label{eq:decomp}
\end{equation}
Here $\sqcup$ means union of parts followed by sorting, and $\nu^{\sqcup n}$ repeats each part of $\nu$ $n$ times. 
Equivalently, the transposed diagram $\mu^t$ is $n$-restricted, that is, $\mu^t_j-\mu^t_{j+1}<n$ for all $j$, and 
$$
\lambda^t=\mu^t+n\nu^t.
$$
Leclerc and Thibon proved that the basis $G^-(\lambda)$ behaves well with respect to the decomposition \eqref{eq:decomp} and the action of the Heisenberg algebra.

\begin{theorem}(\cite[Theorem 5.1]{LT})
\label{thm: LT tensor product}
Given the decomposition \eqref{eq:decomp}, one has
$$
G^-(\lambda^t)=s_{\nu^t}[b_-]G^-(\mu^t).
$$
\end{theorem}
This motivates the following definition.

\begin{definition}
For the pair $(\mu,\nu)$ determined by \eqref{eq:decomp}, define
\begin{equation}
 v_\lambda=v_{\mu,\nu}:=s_\nu[b_-]G(\mu).
 \label{eq:v}
\end{equation}
\end{definition}
The isomorphism \eqref{eq:tensor} implies that the vectors $v_\lambda$ form a basis of $\F$. They are bar invariant and homogeneous of degree $|\mu|+n|\nu|=|\lambda|$. If $\lambda$ is $n$-regular, then $\nu=\varnothing$, so
$$
 v_\lambda=G(\lambda).
$$ 
For $\mu=\emptyset$ we get $\lambda=\nu^{\sqcup n}$ and Theorem \ref{thm: LT tensor product} implies
$$
v_{\nu^{\sqcup n}}=v_{\emptyset,\nu}=s_\nu[b_-]\vac=G^-(n\nu).
$$
The following example shows that in general the vectors $v_{\lambda}$ are neither of the form $G(\alpha)$ nor of the form $G^-(\alpha)$.

\begin{example} 
Take $n=2$ and $\lambda=(2,1,1)$. Then $\mu=(2)$ and $\nu=(1)$, so
\begin{align*}
 v_{(2,1,1)}&=b_{-1}G(2),\\
 b_{-1}\ket2&=\ket4+\ket{2,2}-q^{-1}\ket{2,1,1},\\
 b_{-1}\ket{1,1}&=\ket{3,1}-q^{-1}\ket{2,2}-q^{-1}\ket{1,1,1,1}.
\end{align*}
Therefore
\begin{equation}
 v_{(2,1,1)}=\ket4+q\ket{3,1}-q^{-1}\ket{2,1,1}-\ket{1,1,1,1}.
\end{equation}
It has both a positive and a negative power of $q$ among its coefficients. Thus it is neither any $G(\alpha)$, whose coefficients lie in $\Z[q]$, nor any $G^-(\alpha)$, whose coefficients lie in $\Z[q^{-1}]$.
\end{example}

\section{The operator $H$}\label{sec:H}
\subsection{Definition of $H$}
Define the semilinear transposition by
\begin{equation}
 J\left(\sum_\lambda a_\lambda(q)\ket\lambda\right)
 =\sum_\lambda a_\lambda(q^{-1})\ket{\lambda^t}.
 \label{eq:J}
\end{equation}
Thus $J^2=1$.  
This is the involution denoted by a prime in \cite{LT,Lam}. Let $\iota$ invert $q$ in the standard basis: $\iota\left(\sum_{\lambda}a_{\lambda}(q)\ket{\lambda}\right)=\sum_{\lambda}a_{\lambda}(q^{-1})\ket{\lambda}$. Then
\begin{equation}
 \tau=A(q)\iota,\qquad J=T\iota,
\end{equation}

\begin{definition}
Let $\tau$ be the semilinear bar  involution \eqref{eq:tau}. Define
\begin{equation}
 H=q^{-\Omega}\circ\tau\circ J.
 \label{eq:H}
\end{equation}
\end{definition}
\begin{lemma}
The operator $H$ is $\Q(q)$-linear and has the matrix
\begin{equation}
 H=q^{-\Omega}A(q)T.
 \label{eq:Hmatrix}
\end{equation}
Furthermore, $H^t=H$.
\end{lemma}

\begin{proof}
Both $\tau$ and $J$ are $\Q(q)$-semilinear, so their composition, and hence $H$, is $\Q(q)$-linear. 
Since $\iota T=T\iota$ and $\iota^2=1$, we obtain \eqref{eq:Hmatrix}.

The equations \eqref{eq:A-properties}, together with the commutation of $\Omega$ with $A$ and $T$, give $H^t=H$.
\end{proof}







\begin{example}
For $n=2$ in degree $2$, $\Omega=I$ and
$$
 H=q^{-1}\begin{pmatrix}1&0\\q-q^{-1}&1\end{pmatrix}
 \begin{pmatrix}0&1\\1&0\end{pmatrix}
 =\begin{pmatrix}0&q^{-1}\\q^{-1}&1-q^{-2}\end{pmatrix}.
$$
\end{example}

\subsection{Commutation relations}
In the following formulas, $f_i(q^{-1})$ and $b_k(q^{-1})$ mean entrywise substitution $q\mapsto q^{-1}$ in the standard-basis matrices. 

\begin{lemma}\label{lem:A-commutation}
We have
\begin{align}
 A(q)^{-1}f_i(q)A(q)&=f_i(q^{-1}),\label{eq:A-f}\\
 A(q)^{-1}q^{h_i}A(q)&=q^{h_i},\label{eq:A-h}\\
 A(q)^{-1}b_k(q)A(q)&=
 \begin{cases}
 q^{-2(n-1)k}b_k(q^{-1}),&k>0,\\
 b_k(q^{-1}),&k<0.
 \end{cases}\label{eq:A-b}
\end{align}
\end{lemma}
\begin{proof}
Since $\tau=A(q)\iota$, the relation $\tau f_i=f_i\tau$ is equivalent to
$A(q)f_i(q^{-1})=f_i(q)A(q)$, proving \eqref{eq:A-f}. The same argument applied to $\tau b_{-r}=b_{-r}\tau$ proves \eqref{eq:A-b} for $k<0$. For positive indices, we get
\begin{equation}
 \tau b_r\tau
 =\frac{\kappa_r(q^{-1})}{\kappa_r(q)}b_r
 =q^{2(n-1)r}b_r,\qquad r>0.
 \label{eq:bar-positive}
\end{equation}
Since $\tau b_r\tau=A(q)b_r(q^{-1})A(q)^{-1}$, rearranging gives \eqref{eq:A-b} for $k>0$.

Equation \eqref{eq:A-h} follows from Theorem \ref{thm: LT matrix A}(b). Indeed, if $|\lambda|=|\mu|$ and $\core(\lambda)=\core(\mu)$ then $N_i(\lambda)=N_i(\mu)$ for all $i$.

\end{proof}

\begin{lemma}\label{lem:M-commutation}
The following identities hold:

a) The operator $T$ commutes with $f_i$ and $b_k$ as follows:
\begin{align}
 Tf_i(q)T
 &=f_{-i}(q^{-1})q^{h_{-i}-1},\label{eq:T-f}\\
 Tb_k(q)T&=(-1)^{nk-1}q^{-(n-1)|k|}b_k(q^{-1});\label{eq:T-b}
\end{align}

b) The operator $H$ commutes with $f_i$ and $b_k$ as follows:
\begin{align}
 Hf_i(q)H^{-1}&=f_{-i}(q),\label{eq:H-f-lemma}\\
 Hb_k(q)H^{-1}&=(-1)^{nk-1}q^{nk}b_k(q).\label{eq:H-b-lemma}
\end{align}
Moreover, $Hq^{h_i}H^{-1}=q^{h_{-i}}$, $He_iH^{-1}=e_{-i}$, and $H\vac=\vac$.
\end{lemma}
\begin{proof}
a)
Let $j=-i\pmod n$, let $\gamma$ be a $j$-addable box of $\lambda$, and put $\mu=\lambda\cup\{\gamma\}$. Transposition reverses residues and exchanges right and left. Thus the coefficient of $\ket\mu$ in $Tf_i(q)T\ket\lambda$, equivalently, the coefficient of $\ket{\mu^t}$ in $f_i(q)\ket{\lambda^t}$, equals
$q^{\eta_j^L(\lambda,\gamma)}$. The coefficient of $\ket\mu$ in $f_j(q^{-1})\ket\lambda$ is $q^{-\eta_j^R(\lambda,\gamma)}$. Since the  box $\gamma$ is excluded from both counts,
\[
 \eta_j^R(\lambda,\gamma)+\eta_j^L(\lambda,\gamma)=\eta_j(\lambda)-1.
\]
As $\eta_j(\lambda)$ is the eigenvalue of $h_j$, this proves \eqref{eq:T-f}.

To prove \eqref{eq:T-b}, we first compute $TV_r(q)T$: 
\begin{align}
 TV_r(q)T\ket\lambda
 &=\sum_{\stackrel{\rho/\lambda^t\text{ horizontal}}{\text{ribbon strip}}}
 (-q)^{-h(\rho/\lambda^t)}\ket{\rho^t}\notag\\
 &=\sum_{\stackrel{\mu/\lambda\text{ vertical}}{\text{ribbon strip}}}
 (-q)^{-h((\mu/\lambda)^t)}\ket\mu.
 \label{eq:T-strip-action}
\end{align}
Every strip in these sums contains $r$ ribbons. A vertical ribbon strip means the transpose of a horizontal ribbon strip, equipped with its transposed tiling.

An $n$-ribbon consists of $n$ boxes connected by $n-1$ steps along its path. If its height is $h$, exactly $h$ steps are vertical and $n-1-h$ are horizontal. Transposition exchanges the two types of steps, so
\[
 h(R^t)=n-1-h(R).
\]
Consequently, for a strip of $r$ ribbons,
\[
 h((\mu/\lambda)^t)=(n-1)r-h(\mu/\lambda).
\]
Substituting in \eqref{eq:T-strip-action} gives
\begin{equation}
 TV_r(q)T\ket\lambda
 =(-q)^{-(n-1)r}
 \sum_{\stackrel{\mu/\lambda\text{ vertical}}{\text{ribbon strip}}}
 (-q)^{h(\mu/\lambda)}\ket\mu=(-q)^{-(n-1)r}\widetilde V_r(q^{-1})\ket\lambda.
\end{equation}
The last equation follows from \cite[\S1.2 and Proposition 11]{Lam} where
$\widetilde V_r=e_r[b_-]$. 
Since
\begin{align*}
 V(z;q)&=\exp\left(\sum_{r\geq1}\frac{b_{-r}(q)}r z^r\right),\\
 \widetilde V(z;q)&=\exp\left(\sum_{r\geq1}(-1)^{r-1}\frac{b_{-r}(q)}r z^r\right),
\end{align*}
we get
\begin{align*}
 Tb_{-r}(q)T=(-1)^{nr-1}q^{-(n-1)r}b_{-r}(q^{-1}).
\end{align*}
Similarly, we get
\[
 Tb_r(q)T=(-1)^{nr-1}q^{-(n-1)r}b_r(q^{-1}).
\]
This proves \eqref{eq:T-b}.



b)
Using a) and Lemmas \ref{lem:Omega commutation} and \ref{lem:A-commutation}, we find
\begin{align*}
 Hf_i(q)H^{-1}
 &=q^{-\Omega}A(q)Tf_i(q)TA(q)^{-1}q^\Omega\\
 &=q^{-\Omega}A(q)f_{-i}(q^{-1})q^{h_{-i}-1}A(q)^{-1}q^\Omega\\
 &=q^{-\Omega}f_{-i}(q)q^{h_{-i}-1}q^\Omega
 =f_{-i}(q).
\end{align*}
 Similarly, writing $\mathbf1_{k>0}$ for the indicator of a positive index,
\begin{align*}
 Hb_k(q)H^{-1}
 &=(-1)^{nk-1}q^{-(n-1)|k|}
 q^{-\Omega}A(q)b_k(q^{-1})A(q)^{-1}q^\Omega\\
 &=(-1)^{nk-1}q^{-(n-1)|k|+2(n-1)k\mathbf1_{k>0}}
 q^{-\Omega}b_k(q)q^\Omega\\
 &=(-1)^{nk-1}q^{-(n-1)|k|+2(n-1)k\mathbf1_{k>0}+k}b_k(q)\\
 &=(-1)^{nk-1}q^{nk}b_k(q).
\end{align*}

We have $Tq^{h_i}T=q^{h_{-i}}$ and the operators $A$ and $q^\Omega$ commute with $h_i$; therefore $Hq^{h_i}H^{-1}=q^{h_{-i}}$. All factors of $H$ fix the vacuum. Finally, let $e'_i=He_iH^{-1}$. The identities already proved and the quantum affine relations imply
\[
 [e'_i,f_j]=[e_{-i},f_j],\qquad [e'_i,b_k]=0.
\]
Thus $e'_i-e_{-i}$ commutes with every $f_j$ and every creation boson and annihilates the vacuum. Since their words on the vacuum span $\F$, this difference vanishes.
\end{proof}

\subsection{The square of $H$ as a bosonic exponential}

\begin{theorem}\label{thm:H-square}
The operator $B:=H^2$ commutes with the  quantum affine action and is given by the normally ordered exponential
\begin{equation}
 B=:\!\exp\left(-\sum_{r\geq1}\frac{1-q^{-2r}}r\,b_{-r}b_r\right)\!: .
 \label{eq:B-normal}
\end{equation}
Furthermore, $B$ is diagonal in the basis $v_{\mu,\nu}$:
\begin{equation}
 Bv_{\mu,\nu}=q^{-2n|\nu|}v_{\mu,\nu}.
 \label{eq: B diagonal}
\end{equation}
\end{theorem}
\begin{proof}
Applying Lemma~\ref{lem:M-commutation} twice cancels the residue reversal and the signs. We obtain
\begin{equation}
 Bf_iB^{-1}=f_i,\qquad Be_iB^{-1}=e_i,\qquad
 Bq^{h_i}B^{-1}=q^{h_i},\qquad Bb_kB^{-1}=q^{2nk}b_k.
 \label{eq:B-intertwining}
\end{equation}
Also $B\vac=\vac$. Thus $B$ commutes with the  quantum affine algebra. It remains to prove that the right hand side of \eqref{eq:B-normal} satisfies the same commutation relations with $b_k$.  Since $b_r,b_{-r}$ commute with $b_s$ for $s\neq \pm r$, it is sufficient to consider the exponential
$$
E_r=:\!\exp\left(-\frac{1-q^{-2r}}r\,b_{-r}b_r\right)\!:=\sum_{m=0}^{\infty}\frac{1}{m!}\left(-\frac{1-q^{-2r}}r\right)^mb_{-r}^mb_r^m.
$$
We have
$$
[b_{-r}^mb_r^m,b_r]=-m\kappa_rb_{-r}^{m-1}b_r^m,
$$
so
$$
[E_r,b_r]=\sum_{m=0}^{\infty}\frac{-m\kappa_r}{m!}\left(-\frac{1-q^{-2r}}r\right)^mb_{-r}^{m-1}b_r^m=\kappa_r\left(\frac{1-q^{-2r}}r\right)E_rb_r=
$$
$$
(1-q^{-2nr})E_rb_r.
$$
Therefore 
$$
b_rE_r=E_rb_r-[E_r,b_r]=q^{-2nr}E_rb_r,\ E_rb_rE_{r}^{-1}=q^{2nr}b_r.
$$
A similar argument shows $E_rb_{-r}E_{r}^{-1}=q^{-2nr}b_{-r}$, this completes the proof of \eqref{eq:B-normal}.

Next, we prove \eqref{eq: B diagonal}.
Since $B$ commutes with $f_i$ and preserves $\vac$, it preserves the subspace $V=U_q^-\vac$ and acts on it as the identity. Therefore $BG(\mu)=G(\mu)$ if $\mu$ is $n$-regular. Now
$$
Bv_{\mu,\nu}=Bs_{\nu}\bigl[p_r\mapsto b_{-r}\bigr]G(\mu)=
s_{\nu}\bigl[p_r\mapsto q^{-2nr}b_{-r}\bigr]BG(\mu)=q^{-2n|\nu|} v_{\mu,\nu}.
$$

\end{proof}


\begin{corollary}\label{cor:B-gauss}
The standard-basis matrix of $B=H^2$ has the Gauss decomposition
\begin{equation}
 {B=L(q)\mathsf{D}(q)U(q),\qquad
 L(q)=A(q),\quad \mathsf{D}(q)=q^{-2\Omega},\quad
 U(q)=L(q)^t=TL(q)T.}
 \label{eq:B-gauss}
\end{equation}
Here $L(q)$ and $U(q)$ are respectively lower and upper unitriangular, and the diagonal entries are
\begin{equation}
 \mathsf{D}(q)_{\lambda\lambda}
 =q^{-2\omega_n(\lambda)}.
\end{equation}
\end{corollary}
\begin{proof}
The matrices $A(q)$ and $T$ commute with $\Omega$, and $TA(q)T=A(q)^t$. Hence
\begin{align}
 B=H^2
 &=q^{-\Omega}A(q)Tq^{-\Omega}A(q)T\notag\\
 &=q^{-2\Omega}A(q)TA(q)T\notag\\
 &=A(q)q^{-2\Omega}A(q)^t.
\end{align}
This is an $LDU$ factorization because $A(q)$ is lower unitriangular by Theorem \ref{thm: LT matrix A} and $q^{-2\Omega}$ is invertible and diagonal. Such a factorization with unitriangular factors $L(q)$ and $U(q)$ is unique for any given degree.
\end{proof}

\begin{corollary}\label{cor:polynomiality}
Every standard-basis matrix coefficient of $q^{-\Omega}A(q)$ is a polynomial in $q^{-1}$ with integer coefficients. Equivalently, in every  degree, we have
\begin{equation}
 q^{-\Omega}A(q)\in\operatorname{Mat}\bigl(\Z[q^{-1}]\bigr).
\end{equation}
The same conclusion holds for the standard-basis matrix of $H$.
\end{corollary}
\begin{proof}
Let $\F[d]$ denote the span of $\ket{\lambda}$  with $|\lambda|=d$, so that all matrices acting on $\F[d]$ are finite.  The entries of $A(q)$ belong to $\Z[q,q^{-1}]$, and the eigenvalues of $\Omega$ are integers. Hence the entries of $H=q^{-\Omega}A(q)T$ are Laurent polynomials with integer coefficients. Recall also that $H^t=H$.

By Theorem~\ref{thm:H-square}, 
we obtain
\begin{equation}
 \operatorname{tr}_{\F[d]}(H^2)=\operatorname{tr}_{\F[d]}(B)
 =\sum_{\substack{\mu\ n\text{-regular},\ \nu\in\mathcal P\\
 |\mu|+n|\nu|=d}}q^{-2n|\nu|}
 \in\Z[q^{-1}].
 \label{eq:trace-H-square}
\end{equation}
On the other hand, the symmetry of $H$ gives
\begin{equation}
 \operatorname{tr}_{\F[d]}(H^2)
 =\sum_{\lambda,\rho\vdash d}
 H_{\lambda\rho}(q)H_{\rho\lambda}(q)
 =\sum_{\lambda,\rho\vdash d}H_{\lambda\rho}(q)^2.
 \label{eq:trace-squares}
\end{equation}
Suppose some entry of $H$ has a positive power of $q$, and let $M>0$ be the largest exponent occurring among all its entries. Write
\[
 H_{\lambda\rho}(q)=a_{\lambda\rho}q^M
 +\text{terms of degree strictly smaller than }M,
\]
where $a_{\lambda\rho}\in\Z$ and at least one $a_{\lambda\rho}$ is nonzero. The coefficient of $q^{2M}$ in \eqref{eq:trace-squares} is
\[
 \sum_{\lambda,\rho\vdash d}a_{\lambda\rho}^{\,2}>0.
\]
This contradicts \eqref{eq:trace-H-square}, which contains no positive powers of $q$. Thus all entries of $H$ belong to $\Z[q^{-1}]$. Finally, $q^{-\Omega}A(q)=HT$, and the right multiplication by $T$ only permutes columns. 
\end{proof}

\begin{remark}[Degree bound for the bar matrix]\label{rem:A-degree-bound}
Since
\[
 (q^{-\Omega}A(q))_{\lambda\mu}
 =q^{-\omega_n(\lambda)}A_{\lambda\mu}(q),
\]
Corollary~\ref{cor:polynomiality} is equivalent to the bound
\begin{equation}
 \deg_q A_{\lambda\mu}(q)
 \leq\omega_n(\lambda).
 \label{eq:A-degree-bound}
\end{equation}
for every nonzero entry. Here $\deg_q$ denotes the largest exponent in a Laurent polynomial. Whenever $A_{\lambda\mu}(q)\ne0$, the partitions $\lambda$ and $\mu$ have the same size and core, so $\omega_n(\lambda)=\omega_n(\mu)$ and either label may be used in the bound.
\end{remark}

\section{The Mullineux involution}
\label{sec:mullineux}

\subsection{Kashiwara operators and crystals}

Let $V=V_{\Lambda_0}=U_q^-\vac$. We distinguish the Chevalley operators $f_i$, the Kashiwara operators $\widetilde f_i$, and the crystal operators $f_i^{\mathrm{cr}}$. 

We define divided powers $f_i^{(a)}=f_i^a/[a]_q!$.
For a weight vector $u\in V$, the $i$-string decomposition is
\begin{equation}
 u=\sum_{a\geq0}f_i^{(a)}u_a,\qquad e_i u_a=0.
 \label{eq:string-decomposition}
\end{equation}
The sum is finite and the string decomposition is unique. 

\begin{definition}
The Kashiwara operator $\widetilde{f}_i$ is defined by 
$$
 \widetilde f_i u=\sum_{a\geq0}f_i^{(a+1)}u_a
 $$
 where $u$ has decomposition \eqref{eq:string-decomposition}.
\end{definition}

\begin{lemma}
We have $H\widetilde{f}_i=\widetilde{f}_{-i}H$ for all $i$.
\end{lemma}
\begin{proof}
Since $H$ fixes the parameter $q$ and satisfies $Hf_i=f_{-i}H$ and $He_i=e_{-i}H$, we have
\[
 Hf_i^{(a)}=f_{-i}^{(a)}H,
 \qquad e_{-i}Hu_a=He_i u_a=0.
\]
Thus $Hu=\sum_a f_{-i}^{(a)}Hu_a$ is its $(-i)$-string decomposition. Using the defining formula in \eqref{eq:string-decomposition} gives
\begin{equation}
 H\widetilde f_i u
 =\sum_a f_{-i}^{(a+1)}Hu_a
 =\widetilde f_{-i}Hu.
 \label{eq:H-Kashiwara}
\end{equation}
\end{proof}



Put $I=\mathbb Z/n\mathbb Z$, and let $P$, $\alpha_i$, and $h_i$ denote
the weight lattice, simple roots, and simple coroots of
$\widehat{\mathfrak{sl}}_n$, respectively. We recall the crystal data
in the integrable setting used here; see~\cite{Kashiwara,KleshchevIII}. A crystal consists of a set
$\mathcal B$ of vertices, a weight map $\operatorname{wt}:\mathcal B\to P$,
and raising and lowering operators
\[
 e_i^{\mathrm{cr}},f_i^{\mathrm{cr}}:
 \mathcal B\sqcup\{0\}\longrightarrow\mathcal B\sqcup\{0\},
 \qquad i\in I.
\]
Here $0$ is an auxiliary symbol, and
$e_i^{\mathrm{cr}}0=f_i^{\mathrm{cr}}0=0$. For $\beta,\beta'\in\mathcal B$,
\[
 f_i^{\mathrm{cr}}\beta=\beta'
 \quad\Longleftrightarrow\quad
 e_i^{\mathrm{cr}}\beta'=\beta,
 \qquad
 \operatorname{wt}(\beta')=\operatorname{wt}(\beta)-\alpha_i
 \quad\text{when these conditions hold}.
\]
The $i$-strings are finite, and their lengths on either side of a vertex
are
\[
 \varepsilon_i(\beta)=\max\{r\geq0:(e_i^{\mathrm{cr}})^r \beta\ne0\},
 \qquad
 \varphi_i(\beta)=\max\{r\geq0:(f_i^{\mathrm{cr}})^r \beta\ne0\}.
\]
These satisfy
$\varphi_i(\beta)-\varepsilon_i(\beta)=\langle h_i,\operatorname{wt}(\beta)\rangle$. 
The associated \emph{crystal graph} has an arrow
$\beta\xrightarrow{\ i\ }\beta'$ precisely when $f_i^{\mathrm{cr}}\beta=\beta'$.
A vertex is highest weight if all the operators $e_i^{\mathrm{cr}}$
annihilate it.

For $V=V_{\Lambda_0}$, we use \emph{Kleshchev's crystal} \cite{KleshchevIII}, whose vertices
are
\[
 \mathcal B=B(\Lambda_0)
   =\{\beta_\lambda:\lambda\text{ is an }n\text{-regular partition}\},
 \qquad
 \operatorname{wt}(\beta_\lambda)
   =\Lambda_0-\sum_{i\in I}N_i(\lambda)\alpha_i.
\]
Recall that $n$-regular means that no positive part occurs $n$ or more
times. We use the English convention of Section~\ref{sec: partitions}: a node
$\gamma=(a,b)$ has residue $\operatorname{res}(\gamma)=b-a\pmod n$.
A node is addable or removable if adjoining or deleting it gives the
Young diagram of a partition.

Fix $i\in I$. Read all addable and removable nodes of residue $i$
\emph{from bottom to top}, that is, in decreasing order of their row
indices. Write $+$ for an addable node and $-$ for a removable node.
This word is the \emph{$i$-signature} of $\lambda$. Repeatedly delete
adjacent pairs $-+$ until none remain, retaining the node attached to
each surviving sign. The resulting \emph{reduced $i$-signature} is
independent of the order of the deletions and has the form
\[
 \underbrace{+\cdots+}_{\varphi_i(\beta_\lambda)}
 \underbrace{-\cdots-}_{\varepsilon_i(\beta_\lambda)}.
\]
The removable nodes whose minus signs survive are the \emph{$i$-normal
nodes}; the addable nodes whose plus signs survive are the
\emph{$i$-conormal nodes}. The \emph{$i$-good removable node}
$\gamma_i^-(\lambda)$ is the node of the \emph{leftmost surviving minus
sign}, equivalently the lowest $i$-normal node. The \emph{$i$-cogood
addable node} $\gamma_i^+(\lambda)$ is the node of the \emph{rightmost
surviving plus sign}, equivalently the highest $i$-conormal node.
The latter is also called the \emph{good addable $i$-node}.

The crystal operators are given by
\[
 \begin{aligned}
 f_i^{\mathrm{cr}}\beta_\lambda
  & =\begin{cases}
     \beta_{\lambda\cup\{\gamma_i^+(\lambda)\}},
       &\text{if an $i$-cogood addable node exists},\\
     0,&\text{otherwise},
    \end{cases}\\[6pt]
 e_i^{\mathrm{cr}}\beta_\lambda
  & =\begin{cases}
     \beta_{\lambda\setminus\{\gamma_i^-(\lambda)\}},
       &\text{if an $i$-good removable node exists},\\
     0,&\text{otherwise}.
    \end{cases}
 \end{aligned}
\]
These operations preserve $n$-regularity whenever their values are
nonzero, and they are partial inverses of each other. The numbers of surviving signs
are exactly the string lengths $\varphi_i$ and $\varepsilon_i$ above.
Since each cancellation removes one sign of each kind, the notation
of Section~\ref{sec: partitions} gives
\[
 \varphi_i(\beta_\lambda)-\varepsilon_i(\beta_\lambda)
  =\eta_i(\lambda)
  =\langle h_i,\operatorname{wt}(\beta_\lambda)\rangle.
\]
The vertex $\beta_\varnothing$ is the unique highest-weight vertex, and
every $n$-regular partition $\lambda$ can be reached by a path
\[
 \beta_\lambda
   =f_{i_r}^{\mathrm{cr}}\cdots f_{i_1}^{\mathrm{cr}}\beta_\varnothing,
 \qquad r=|\lambda|.
\]
Thus the graph is connected and realizes the highest-weight crystal
of the basic representation $V_{\Lambda_0}$; see~\cite[
\S\S4.1--4.2 and Proposition~4.1]{KleshchevIII}. 

For example, when $n=3$ and $\lambda=(3,2)$, the $0$-signature consists
of the removable node $(2,2)$ followed by the addable node $(1,4)$.
It is therefore $-+$ and reduces to the empty word. Consequently
$e_0^{\mathrm{cr}}\beta_{(3,2)}=f_0^{\mathrm{cr}}\beta_{(3,2)}=0$.

Under the identification with the crystal basis of $V$, the vertex
$\beta_\lambda$ is the reduction of $G(\lambda)$, and $f_i^{\mathrm{cr}}$
is induced by the Kashiwara operator $\widetilde f_i$ on the crystal
lattice modulo $q$. We now recall this lattice and its reduction map.
 
Let
\[
 \mathcal A_0=\{a(q)\in\Q(q):a(q)\text{ is regular at }q=0\}.
\]
The lower crystal lattice of $V$ is
\begin{equation}
 \mathcal L=\sum_{r\geq0}\ \sum_{i_1,\ldots,i_r}
 \mathcal A_0\,\widetilde f_{i_r}\cdots\widetilde f_{i_1}\vac.
 \label{eq:basic-crystal-lattice}
\end{equation}
This is the lattice over functions regular at $q=0$, not the full standard-basis $\Z[q]$-lattice $\mathcal L_+$ used in Section~\ref{sec:bases}. 
Furthermore, define $\mathcal A=\Q[q,q^{-1}]$ and
\[
 V_{\mathcal A}=U_{\mathcal A}^-\vac,
\]
where $U_{\mathcal A}^-$ is generated by the divided powers $f_i^{(a)}$. 
Consider the projection
\[
 \pi:\mathcal L\longrightarrow\mathcal L/q\mathcal L
\]
and define $\beta_{\lambda}=\pi(G(\lambda))$. 
The Kashiwara's global-basis theorem says that there is an isomorphism of $\Q$-vector spaces
\begin{equation}
 V_{\mathcal A}\cap\mathcal L\cap\tau(\mathcal L)
 \xrightarrow{\ \pi\ }\mathcal L/q\mathcal L.
 \label{eq:balanced-triple}
\end{equation}
The vector $G(\lambda)$ is the unique lift of $\beta_\lambda$ in this intersection; it is bar invariant. Kashiwara's crystal-basis theorem gives
\begin{equation}
 \pi(\widetilde f_i u)=f_i^{\mathrm{cr}}\pi(u),\qquad u\in\mathcal L.
 \label{eq:crystal-compatibility}
\end{equation}
 See \cite{Kashiwara} for the crystal and global-basis construction and \cite[Theorem 4.1]{LT} for its identification with $G(\lambda)$ on the regular part of Fock space.


\subsection{The extended Mullineux involution}
Let $m_n$ denote the Mullineux involution on $n$-regular partitions. We use the crystal characterization of the Mullineux involution
due to Kleshchev \cite[Algorithm~4.8]{KleshchevIII}, extended to
Hecke algebras by Brundan \cite[\S2.9]{Brundan}
(see also \cite[Theorem~4.6]{DJ}):
if a path from the vacuum to an $n$-regular partition $\mu$
has successive residue labels $i_1,\ldots,i_r$, then negating
these labels gives a path to $m_n(\mu)$.
In formulas,
\begin{equation}
 \beta_\mu=f^{\mathrm{cr}}_{i_r}\cdots f^{\mathrm{cr}}_{i_1}\beta_\varnothing
 \quad\Longrightarrow\quad
 \beta_{m_n(\mu)}=f^{\mathrm{cr}}_{-i_r}\cdots f^{\mathrm{cr}}_{-i_1}\beta_\varnothing.
 \label{eq:Mullineux-crystal}
\end{equation}
The result is independent of the chosen path. This description is recalled in \cite[Theorem 4.6]{DJ}. For its representation-theoretic interpretation at arbitrary $n\geq2$, see Brundan \cite{Brundan}, who proves the Hecke-algebra analogue of the modular branching rule and describes the Mullineux map induced by the sign twist. 

Recall the  decomposition \eqref{eq:decomp}:
\begin{equation}
 \lambda=\mu\sqcup\nu^{\sqcup n},\qquad \mu\text{ $n$-regular}.
\end{equation}
We define the extended Mullineux involution by
\begin{equation}
 m_n^{\mathrm{ext}}(\lambda)
 =m_n(\mu)\sqcup(\nu^t)^{\sqcup n}.
 \label{eq:extended-Mullineux}
\end{equation}
Equivalently, on pairs it sends $(\mu,\nu)$ to $(m_n(\mu),\nu^t)$. Uniqueness of the decomposition and the identities $m_n^2=1$ and $(\nu^t)^t=\nu$ show that \eqref{eq:extended-Mullineux} is an involution. This is the extension denoted $M_{n,\infty}$ in \cite[Example 3.4(b) and Remark 4.9]{DJ}.

The same regular-part/Heisenberg-part pattern occurs in the level-one specialization of the generalized Mullineux construction of \cite[Theorem 2.10 and \S3.3]{GJN}. That construction relates the involution to perverse equivalences, building on the wall-crossing and Heisenberg-crystal framework of \cite{Losev}. 


\begin{theorem}\label{thm:weighted-Mullineux}
For every partition $\lambda=\mu\sqcup\nu^{\sqcup n}$ with $\mu$ $n$-regular, we have
\begin{equation}
 {Hv_\lambda
 =(-1)^{(n-1)|\nu|}q^{-n|\nu|}
 v_{m_n^{\mathrm{ext}}(\lambda)}.}
 \label{eq:weighted-Mullineux}
\end{equation}
In particular, for $n$-regular $\lambda$,
\begin{equation}
 HG(\lambda)=G(m_n(\lambda)).
 \label{eq:H-regular-canonical}
\end{equation}
\end{theorem}
\begin{proof}


We first prove that $H$ preserves $V$, and on $V$ it commutes with the bar involution $\tau$.
Every vector $u\in V$ has a finite expression
\[
 u=\sum_{\mathbf i}c_{\mathbf i}(q)
 f_{i_r}\cdots f_{i_1}\vac,
\]
By \eqref{eq:tau}, we have
\[
 \tau u=\sum_{\mathbf i}c_{\mathbf i}(q^{-1})
 f_{i_r}\cdots f_{i_1}\vac.
\]
Lemma~\ref{lem:M-commutation} and $H\vac=\vac$ give
\[
 Hu=\sum_{\mathbf i}c_{\mathbf i}(q)
 f_{-i_r}\cdots f_{-i_1}\vac,
\]
and therefore
\[
 \tau Hu=\sum_{\mathbf i}c_{\mathbf i}(q^{-1})
 f_{-i_r}\cdots f_{-i_1}\vac=H\tau u.
\]
This argument  also shows $H^2|_V=1$. Equation \eqref{eq:H-Kashiwara} shows that $H$ sends each Kashiwara word on the vacuum to the word with all residues negated. As $H$ is $\Q(q)$-linear, it leaves its scalar coefficient in $\mathcal A_0$ unchanged. Hence \eqref{eq:basic-crystal-lattice} implies $H\mathcal L\subseteq\mathcal L$. Since $H^2|_V=1$, this inclusion is equality, and
\begin{equation}
 H\mathcal L=\mathcal L,\qquad H(q\mathcal L)=q\mathcal L.
 \label{eq:H-lattice}
\end{equation}
Furthermore, $Hf_i^{(a)}=f_{-i}^{(a)}H$ and $H\vac=\vac$ show that $H$ preserves $V_{\mathcal A}$, with equality because $H^2|_V=1$.


Choose a crystal path
\[
 \beta_\lambda=f^{\mathrm{cr}}_{i_r}\cdots f^{\mathrm{cr}}_{i_1}\beta_\varnothing,
\]
and define its Kashiwara lift
\[
 w_\lambda=\widetilde f_{i_r}\cdots\widetilde f_{i_1}\vac.
\]
By \eqref{eq:crystal-compatibility}, $\pi(w_\lambda)=\beta_\lambda=\pi(G(\lambda))$, so
\begin{equation}
 G(\lambda)-w_\lambda\in q\mathcal L.
 \label{eq:path-congruence}
\end{equation}
Since $\tau G(\lambda)=G(\lambda)$, we get
\begin{equation}
 \tau(HG(\lambda))=HG(\lambda).
 \label{eq:H-G-bar}
\end{equation}


Applying \eqref{eq:H-lattice} to \eqref{eq:path-congruence} now gives
\begin{align}
 \pi(HG(\lambda))=\pi(Hw_\lambda)=\pi\bigl(\widetilde f_{-i_r}\cdots\widetilde f_{-i_1}\vac\bigr)=f^{\mathrm{cr}}_{-i_r}\cdots f^{\mathrm{cr}}_{-i_1}\beta_\varnothing
 =\beta_{m_n(\lambda)}.
 \label{eq:H-crystal-reduction}
\end{align}
The last equality is precisely \eqref{eq:Mullineux-crystal}.
Thus $HG(\lambda)$ is a bar-invariant vector in $ V_{\mathcal A}\cap\mathcal L\cap \tau(\mathcal L)$. Its reduction is given by \eqref{eq:H-crystal-reduction}, so uniqueness in \eqref{eq:balanced-triple} proves
\[
 HG(\lambda)=G(m_n(\lambda)).
\]
This completes the regular case.
 
Now let $\lambda=\mu\sqcup\nu^{\sqcup n}$. For $r>0$, Lemma~\ref{lem:M-commutation} gives
\[
 Hb_{-r}H^{-1}=(-1)^{nr-1}q^{-nr}b_{-r}=a^r(-1)^{r-1} b_{-r},
\]
where $a=(-1)^{n-1}q^{-n}$. 
Therefore
$$
 Hv_\lambda=Hs_{\nu}\bigl[p_r\mapsto b_{-r}\bigr]G(\mu)=
 s_\nu\bigl[p_r\mapsto a^r(-1)^{r-1}  b_{-r}\bigr]HG(\mu)=
 $$
 $$
 a^{|\nu|}s_{\nu^t}\bigl[p_r\mapsto b_{-r}\bigr]G(m_n(\mu))=(-1)^{(n-1)|\nu|}q^{-n|\nu|}
 v_{m_n^{\mathrm{ext}}(\lambda)}.
$$
as required.
\end{proof}


\begin{remark}
Our basis $v_\lambda$ coincides with the Leclerc--Thibon
canonical basis $G(\lambda)$ for $n$-regular partitions.
In particular, the half-monodromy operator acts on these
canonical basis vectors by the Mullineux involution. Our main theorem, together with the comparison between
the bases $v_\lambda$ and $G(\lambda)$, shows that the
extended Mullineux involution also governs the leading
asymptotics of the half-monodromy action in the full
canonical basis as $q\to0$.

Namely, if $\lambda=\mu\sqcup\nu^{\sqcup n}$ with $\mu$
$n$-regular, then
\[
\lim_{q\to0}q^{n|\nu|}HG(\lambda)
=
(-1)^{(n-1)|\nu|}
G\bigl(m_n^{\mathrm{ext}}(\lambda)\bigr),
\]
where the limit is taken coefficient-wise in the canonical
basis, treating its labels as fixed. Equivalently,
\[
HG(\lambda)
=
(-1)^{(n-1)|\nu|}q^{-n|\nu|}
G\bigl(m_n^{\mathrm{ext}}(\lambda)\bigr)
+\dots,
\]
where the omitted terms have coefficients involving only
powers of $q$ strictly greater than $-n|\nu|$.
\end{remark}

\end{document}